\documentclass[11pt]{article}

\AtEndDocument{\bigskip{\footnotesize

  \noindent
  \textsc{Brayan Ferreira}\\
  \textsc{Departamento de Matemática, Universidade Federal do Esp\'irito Santo}\\
\textsc{Av. Fernando Ferrari 514, 29075-910, Vit\'oria, ES, Brazil}\\
  \textit{E-mail}: \texttt{brayan.ferreira@ufes.br}

  \medskip

  \noindent
  \textsc{Marcelo Miranda}\\
  \textsc{Departamento de Matem\'atica, IME, Universidade de S\~ao Paulo}\\
  \textsc{Rua do Mat\~ao 1010, 05508-090 S\~ao Paulo, SP, Brazil}\\
  \textit{E-mail}: \texttt{marcelo.miranda@ime.usp.br}

  }}

\usepackage[a4paper, total={6in, 8in}]{geometry}
\usepackage{amsmath,amssymb,amsthm,mathtools}
\usepackage{mathrsfs}
\usepackage{hyperref}
\usepackage{xcolor}
\usepackage{enumitem}

\newtheorem{theorem}{Theorem}[section]
\newtheorem{proposition}[theorem]{Proposition}
\newtheorem{lemma}[theorem]{Lemma}
\newtheorem{corollary}[theorem]{Corollary}
\newtheorem{remark}[theorem]{Remark}

\newcommand{\R}{\mathbb{R}}
\newcommand{\T}{\mathbb{T}}
\newcommand{\D}{\mathbb{D}}
\newcommand{\Z}{\mathbb{Z}}
\newcommand{\Q}{\mathbb{Q}}
\newcommand{\N}{\mathbb{N}}
\newcommand{\DC}{\operatorname{DC}}
\newcommand{\vol}{\operatorname{vol}}

\title{Diophantine Local Rigidity for Reeb Flows with Two Simple Orbits}

\author{
Brayan Ferreira
\and
Marcelo Miranda
}

\date{}

\begin{document}
\maketitle

\begin{abstract}
We establish local rigidity for contact forms on $S^3$ with exactly two simple Reeb orbits. Fix an irrational ellipsoid in $\mathbb C^2$ and a Diophantine class. We prove that if a contact form $\lambda$ is sufficiently $C^\infty$-close to the reference ellipsoid form and has exactly two simple Reeb orbits with action ratio in the prescribed class, then $(S^3,\lambda)$ is strictly contactomorphic to the boundary of the ellipsoid determined by the two actions equipped with the restriction of the standard Liouville form. More generally, for a two-orbit contact form with Diophantine action ratio, we obtain the same conclusion without any closeness assumption, provided that the first return map of a disk-like global surface of section, blown up at its unique interior fixed point, is smoothly conjugate to a rigid rotation. We prove this criterion by combining a suspension normal form on the complement of the two orbits with strict local models near them. Near the reference ellipsoid, quantitative estimates on the return maps allow us to apply the annulus rigidity theorem of Fayad and Krikorian. We also establish an analogous local rigidity result for ellipsoid quotient forms on lens spaces.
\end{abstract}

\section{Introduction and main results}
Reeb flows play a central role in symplectic and contact dynamics. In dimension three, they have been extensively studied using methods from classical low-dimensional dynamics, the theory of pseudoholomorphic curves and Seiberg--Witten theory. A \emph{contact form} on a closed three-dimensional manifold $Y$ is a smooth $1$-form $\lambda$ such that $\lambda \wedge d\lambda$ is nowhere vanishing. In the presence of a contact form, we have a global nonsingular vector field $R_\lambda$ uniquely defined by the equations $d\lambda(R_\lambda,\cdot) = 0$ and $\lambda(R_\lambda) \equiv 1$. This vector field is called the \emph{Reeb vector field} and a periodic trajectory $\gamma \colon \R/T\Z \to Y$ of $R$ is often called a \emph{Reeb orbit}. A Reeb orbit is \emph{simple} if $T$ is its minimal period.

The Weinstein conjecture asserts that every closed contact manifold $(Y,\lambda)$ admits at least one Reeb orbit. It was proved in dimension $3$ by Taubes \cite{taubes2007seiberg}. Subsequently, Cristofaro-Gardiner
and Hutchings in \cite[Theorem 1.1]{cristofaro2016one}
established that every contact form on a closed
three-manifold admits at least two simple Reeb orbits. Reeb flows with exactly two simple Reeb orbits form a natural setting for studying rigidity in contact dynamics. The simplest examples arise from irrational ellipsoids. Let $a,b \in \R$ be positive real numbers. Since the complex ellipsoid
$$ E(a,b) = \left\{ (z_1,z_2) \mid \pi \left(\frac{\vert z_1 \vert^2}{a} + \frac{\vert z_2 \vert^2}{b}\right) \leq 1\right\}$$
is a star-shaped region in $\mathbb{C}^2 \cong \R^4$, the standard Liouville form 
$$\lambda_0 = \frac{1}{2}\sum_{j=1}^2 \left( x_j \ dy_j - y_j \ dx_j \right)$$
restricts to a contact form on the boundary $\partial E(a,b)$. If $a/b$ is irrational, the flow admits exactly two simple Reeb orbits, namely the two coordinate circles
$$K_1 = \{z_2 = 0\} \cap \partial E(a,b) \quad \text{and} \quad K_2 = \{z_1 = 0\}\cap \partial E(a,b).$$
Their actions are given by $T_1 = \int_{K_1} \lambda_0 = a$ and $T_2 = \int_{K_2} \lambda_0 = b$. Every other trajectory is dense in an invariant two-torus on which the flow is linear. A natural question is how much of this description is forced by the existence of exactly two simple Reeb orbits.

We say that two contact manifolds $(Y_1,\lambda_1), (Y_2,\lambda_2)$ are strictly contactomorphic if there exists a diffeomorphism $\psi \colon Y_1 \to Y_2$ such that $\psi^*\lambda_2 = \lambda_1$. In particular, strictly contactomorphic contact manifolds have smoothly conjugate Reeb flows with the same time parametrization. Conversely, in dimension three, smooth time-preserving conjugacy of Reeb flows on closed manifolds implies the existence of a strict contactomorphism, see \cite[Proposition~2.1]{geiges2022volume}.

Cristofaro-Gardiner, Hryniewicz, Hutchings and Liu study qualitative properties of a Reeb flow admitting exactly two simple Reeb orbits and establish strong constraints in \cite{cristofaro2023contact}. On $S^3$, the two orbits are irrationally elliptic and form a Hopf link. Moreover, their actions, Seifert rotation numbers and contact volume satisfy the ellipsoid identities, see Theorem \ref{pre:two-orbit} below. These identities alone do not imply strict contactomorphism to an ellipsoid. Indeed, Albers, Geiges and Zehmisch showed in \cite[Theorem~1.2]{albers2022pseudorotations} that the irrational pseudorotations of the disk constructed by Fayad and Katok can be realized as first return maps of Reeb flows on $S^3$ with exactly two simple Reeb orbits. This gives examples of such Reeb flows with ergodic dynamics. Moreover, Abbondandolo, Benedetti and Edtmair
\cite[Theorem~A.1]{abbondandolo2025symplectic} showed that
arbitrarily close, in the $C^\infty$-topology, to any
ellipsoid contact form on $S^3$, there exist contact forms
with exactly two simple Reeb orbits whose Reeb flows admit
a dense trajectory. Thus, even in a neighborhood of an
irrational ellipsoid, the existence of exactly two simple
Reeb orbits does not suffice to guarantee rigidity. 

In \cite[Remark~1.7]{cristofaro2023contact}, the authors
report a suggestion due to Hofer that imposing a
Diophantine condition on the rotation numbers of the two
simple Reeb orbits might force strict contactomorphism
to an irrational ellipsoid. An equivalent question
was raised by Abbondandolo, Benedetti and Edtmair
in \cite[Introduction, Example~2]{abbondandolo2025symplectic}.

In this paper, we give an affirmative answer to this
questions in a neighborhood of an irrational ellipsoid,
under a uniform Diophantine condition on the ratio of
the actions of the two simple Reeb orbits. We regard the form $\lambda_0|_{\partial E(a,b)}$ as a contact form on $S^3$ via the identification
$$\jmath_{a,b}:S^3\to\partial E(a,b),\qquad
 (z_1,z_2)\mapsto
 \left(\sqrt{a/\pi}\,z_1,\sqrt{b/\pi}\,z_2\right),
 \qquad \lambda_{a,b}=\jmath_{a,b}^*\lambda_0.$$
For numbers $\sigma>0$ and $\tau>1$, we define the \emph{Diophantine class}
$$ \DC(\sigma,\tau) =\left\{\alpha\in\R:
 |k\alpha-\ell|\geq\frac1{\sigma k^\tau}, \ 
 \text{ for all } k\in\N_{>0},\ \ell\in\Z\right\}.$$
A number is called \emph{Diophantine} if it belongs to such a class for some $\sigma>0$ and $\tau>1$. This property is preserved under reciprocation of a nonzero number, although the constants need not remain the same. Our main result establishes rigidity near irrational ellipsoids under a uniform Diophantine condition on the action ratio.

\begin{theorem}\label{main:rigidity}
Fix $a,b>0$ with $a/b\notin\Q$, and fix $\sigma>0$, $\tau>1$.
There is a $C^\infty$-neighborhood
$\mathcal U=\mathcal U(a,b,\sigma,\tau)$ of $\lambda_{a,b}$
in the space of smooth contact forms on $S^3$ with the following property. Suppose $\lambda\in\mathcal U$ has exactly two simple Reeb orbits with actions $T_1, T_2>0$. If either $T_2/T_1$ or $T_1/T_2$ belongs to $\DC(\sigma,\tau)$, then
there exists a strict contactomorphism  $$\Phi:(S^3,\lambda) \to (\partial E(T_1,T_2),\lambda_0).$$
\end{theorem}

As a first consequence, we obtain local rigidity up to constant rescaling for contact forms with a fixed Diophantine action ratio.

\begin{corollary}\label{main:fixed-ratio}
Fix $a_0,b_0>0$ with $a_0/b_0$ Diophantine. There is a
$C^\infty$-neighborhood $\mathcal U_0$ of $\lambda_{a_0,b_0}$
such that every $\lambda\in\mathcal U_0$ with exactly two simple Reeb orbits with actions $T_1,T_2$ such that $T_1/T_2=a_0/b_0$ is strictly contactomorphic to $\partial E(T_1,T_2)$. If in addition $\vol(S^3,\lambda)=a_0b_0$, it is strictly
contactomorphic to $\partial E(a_0,b_0)$.
\end{corollary}

\begin{proof}
Choose $\sigma,\tau$ for the Diophantine number $a_0/b_0$ and apply Theorem \ref{main:rigidity}. By \cite[Theorem 1.5]{cristofaro2023contact}, we have $T_1T_2=\vol(S^3,\lambda)$. The volume condition and the fixed ratio give $T_1=a_0$, $T_2=b_0$.
\end{proof}

A \emph{disk-like global surface of section} for the Reeb flow on $(Y,\lambda)$ is the image of an immersion $u\colon D^2\to Y$ such that $u(\partial D^2)$ is a Reeb orbit, the restriction of $u$ to $\operatorname{int}D^2$ is an embedding transverse to $R_\lambda$, and every trajectory in $Y\setminus u(\partial D^2)$ meets $u(\operatorname{int}D^2)$ in both forward and backward time.

The proof of Theorem~\ref{main:rigidity} uses the first return map of a disk-like global surface of section. Blowing up its unique interior fixed point yields a map of the closed annulus. On the circle, the Herman--Yoccoz theorem gives a global result: every orientation-preserving $C^\infty$ circle diffeomorphism with Diophantine rotation number $\alpha$ is $C^\infty$-conjugate to the rigid rotation by $\alpha$~\cite{herman1979conjugaison,yoccoz1984conjugaison}.
For smooth area-preserving pseudorotations of the disk or the annulus with Diophantine rotation number, the corresponding global question remains open~\cite[Question~3.2]{herman1998some}. In our setting, the annulus map is sufficiently close to a rigid rotation for the theorem of Fayad and Krikorian~\cite[Corollary~1]{fayad2009herman} to give a smooth conjugacy on the entire closed annulus; see Theorem~\ref{main:FK} below.

\begin{theorem}\label{main:annular}
Let $\lambda$ be a smooth contact form on $S^3$ with exactly two simple
Reeb orbits $\gamma_1,\gamma_2$, of actions $T_1,T_2$, with $T_1/T_2$
Diophantine. Suppose that, for some disk-like global surface of section
bounded by $\gamma_1$, the first return map blown up at its unique
interior fixed point is smoothly conjugate on the closed annulus to a
rigid rotation. Then $(S^3,\lambda)$ is strictly contactomorphic to
$(\partial E(T_1,T_2),\lambda_0)$.
\end{theorem}


Cristofaro-Gardiner, Hryniewicz, Hutchings, and Liu proved that every closed connected three-manifold admitting a contact form with exactly two simple Reeb orbits is a lens space \cite[Corollary~1.3]{cristofaro2023contact}. Our rigidity result on $S^3$ also yields a rigidity statement for contact forms near ellipsoid quotient forms on lens spaces. Fix $p\geq 2$ and $q\in\Z$ with $\gcd(p,q)=1$. The lens space $L(p,q)$ is the smooth three-dimensional quotient manifold $S^3/\langle g\rangle$, where
$$ g(z_1,z_2)=(e^{2\pi i/p} z_1,e^{2\pi i q/p} z_2).$$
Let $\pi:S^3\to L(p,q)$ be the quotient map, and let
$\bar\lambda_{a,b}$ denote the contact form determined by
$\pi^*\bar\lambda_{a,b}=\lambda_{a,b}$.

\begin{corollary}\label{main:lens-rigidity}
Fix $a,b>0$ with $a/b\notin\Q$, and fix $\sigma>0$, $\tau>1$.
There is a $C^\infty$-neighborhood $\mathcal U$ of
$\bar\lambda_{a,b}$ in the space of smooth contact forms on $L(p,q)$ with the following property. Suppose $\lambda\in\mathcal U$ has exactly two simple Reeb orbits $\gamma_1,\gamma_2$, with actions $T_1,T_2>0$. If either $T_1/T_2$ or $T_2/T_1$ belongs to $\DC(\sigma,\tau)$, then, after possibly interchanging the labels of the two orbits, there exists a strict contactomorphism 
$$\bar\Phi:(L(p,q),\lambda)\to (L(p,q),\bar\lambda_{pT_1,pT_2}).$$
\end{corollary}

\subsection{Proof overview}
We first use a diffeomorphism close to the identity to identify the two simple Reeb orbits of the perturbed flow with the coordinate circles of the reference
ellipsoid. Blowing up along the binding, we show that the standard ellipsoid pages remain global surfaces of section for the perturbed flow. We then blow up the unique interior fixed point of the first return map and show that the resulting annulus map is close to a rigid rotation in every finite differentiability class.

Since there are exactly two simple Reeb orbits, the annulus return map has no periodic points in its interior. By the area-preserving property of the first return map, we have the intersection property required by the Fayad--Krikorian result. The hypotheses of \cite[Corollary~1]{fayad2009herman} are thus satisfied. Their theorem provides a smooth conjugacy on the closed annulus to a rigid rotation and hence Theorem \ref{main:rigidity} follows from Theorem \ref{main:annular}. This is the step in which the closeness assumption and the fixed Diophantine constants enter.

To prove Theorem \ref{main:annular}, we reconstruct the contact form from the annulus conjugacy. The area enclosed by the invariant circles defines an action coordinate $I \in [0,T_1]$. In action-angle coordinates $(I,\theta)$ on the annulus, the pullback of $\lambda$ to the page takes the form $I\,d\theta+dU$, for a suitable smooth function $U$ on the closed annulus. In these coordinates, the return map is the rotation $R_\alpha$, and the return time is $T_2+U\circ R_\alpha-U$. 

After changing the suspension time coordinate and choosing the lift $\alpha=T_2/T_1$ of the rotation number, we obtain angular coordinates $(\varphi_1,\varphi_2)$ on the invariant tori. In the resulting coordinates on the complement of the two orbits, the contact form is
$$  I\ d\varphi_1 +T_2\left(1-\frac{I}{T_1}\right)\ d\varphi_2, \qquad 0<I<T_1.$$
This gives a strict contactomorphism between the orbit complements.

It remains to extend the strict contactomorphism smoothly across the two orbits. We symplectically linearize the local Poincar\'e return maps and lift these linearizations to strict contactomorphisms of orbit neighborhoods. On the overlaps, the transition maps act by translations
on the invariant tori. Using a cutoff in the action variable, we construct strict contactomorphisms that cancel these translations near the corresponding ends and coincide with the identity away from them. The resulting map agrees with the local models near both orbits and therefore extends to a strict contactomorphism on all of $S^3$.

This paper is organized as follows. Section~\ref{sec:prelim} reviews the necessary background. In Section~\ref{sec:hypotheses}, we verify the hypotheses of the Fayad--Krikorian theorem. Section~\ref{sec:actionangle} constructs action-angle coordinates and the strict contactomorphism on the orbit complements. Section~\ref{sec:localmodel} gives the local models near the two orbits. Section~\ref{sec:proofs} completes the proofs of the main results.

\vspace{0.5cm}

\noindent \textbf{Use of AI.} We used OpenAI’s ChatGPT to explore proof strategies, develop and refine technical arguments, identify relevant references, and revise parts of the manuscript. The mathematical assistance included work on the proofs of Lemma \ref{lem:hypotheses} and Lemma \ref{local:linearization} below. We take responsibility for the final statements, proofs, and references.

\vspace{0.5cm}

\noindent \textbf{Acknowledgments.} B.F. is grateful to IME-USP for its hospitality during a visit in August 2026, when part of this work was completed. M.M. is grateful to Leonardo Macarini for his comments following a talk on the results of this paper at the VII Mini-Workshop in Symplectic Geometry. M.M is supported by the S\~ao Paulo Research Foundation (FAPESP) under grant No.~2025/21147-7.

\section{Preliminaries}\label{sec:prelim}
\subsection{Return maps and Blow-ups}\label{sec:blowup}
Let $D \subset Y$ be a disk-like global surface of section for the Reeb flow $\varphi^R_t$ on $(Y,\lambda)$. The \emph{first return time} is the smooth map $\tau \colon \operatorname{int}D \to \R_{>0}$ defined as
$$\tau(y) = \inf\{t_+>0 \mid \varphi^R_{t_+}(y) \in \operatorname{int}D\}.$$
The \emph{first return map} $f\colon \operatorname{int} D \to \operatorname{int} D$ is the smooth map defined by $f(y) = \varphi^R_{\tau(y)}(y)$. The transversality condition ensures smoothness of both maps. Denoting $\beta = \lambda|_D$, it is straightforward to check that
$$f^*\beta - \beta = d\tau.$$
In particular, $f^*d\beta = d\beta$, i.e., the first return map preserves the area form $d\beta = d\lambda|_{\operatorname{int}D}$.

If $x_0 \in \operatorname{int}D$ is a fixed point of $f$, the oriented real blow-up $\widehat D$ is the closed annulus obtained by replacing $x_0$ by the circle of oriented rays in $T_{x_0}D$. In oriented local coordinates, the blow-down is given by
$$B_D(r,\theta)=re^{2\pi i\theta}, \quad r\geq 0, \quad \theta \in S^1 = \R/\Z.$$
A smooth orientation-preserving local diffeomorphism fixing $x_0$ lifts smoothly to this blow-up. Indeed, if $A=Df(0)$, then we can write $f(rv)=rV(v,r)$ for
$$V(v,r)=\int_0^1 Df(urv)[v]\,\ d u,
 \quad |v|=1.$$
Since $V(v,0)=Av\neq0$, its norm and its direction give smooth lifted
radial and angular components. The same argument applied to $f^{-1}$
proves that the lift is a diffeomorphism. On the exceptional boundary
its action is $v\mapsto Av/|Av|$.

For an area-preserving map with an irrationally elliptic fixed point, a linear symplectic change of coordinates identifies this boundary action with an irrational rotation. 

\subsection{Suspensions of Reeb flows}
\label{sec:suspensions}

Let $\Sigma\subset Y$ be a connected embedded
surface without boundary, transverse to the Reeb vector field, and suppose that $\Sigma$ is a global surface of section for the flow restricted to an invariant open subset $W\subset Y$. We assume that $\Sigma$ is closed as a subset of $W$.

Denote by $f\colon \Sigma\to\Sigma$ and $\tau \colon \Sigma\to\R_{>0}$ the first return map and the first return time, respectively.
Set $\beta=\lambda|_\Sigma$. Consider the map
$$E:\Sigma\times\R\longrightarrow W, \quad E(x,t)=\varphi^R_t(x).$$
Since the Reeb flow preserves the contact form $\lambda$ and $\lambda(R_\lambda)=1$, we have
\begin{equation}\label{eq:suspension-pullback}
    E^*\lambda=dt+\beta.
\end{equation}
Moreover, the map
$$ G:\Sigma\times\R\longrightarrow\Sigma\times\R, \quad G(x,t)=(f(x),t-\tau(x)),$$
is a diffeomorphism such that $E\circ G=E$. Consequently,
$$G^*(dt+\beta)=dt-d\tau+f^*\beta=dt+\beta,$$
which gives 
\begin{equation}\label{eq:return-identity}
    f^*\beta-\beta=d\tau.
\end{equation}

The map $E$ is a local diffeomorphism by transversality
and is surjective by the global section property. Further, two points of $\Sigma\times\R$ have the same image under $E$ if and only if they differ by an iterate of $G$, since successive intersections of a trajectory with $\Sigma$ are precisely the iterates of the first return map.

Thus, $E$ is a covering map whose group of deck transformations is generated by $G$, and it induces a diffeomorphism
$$\overline E\colon (\Sigma\times\R)/\langle G\rangle \to W.$$
The quotient is called the \emph{suspension} of $f$ with \emph{roof function} $\tau$. By
\eqref{eq:suspension-pullback}, the form $dt+\beta$ descends to a contact form on the suspension for which $\overline E$ is a strict contactomorphism. In these coordinates, the Reeb flow is induced by translation in the time coordinate.

\subsection{Contact forms on $S^3$ with exactly two simple Reeb orbits}
We recall Cristofaro-Gardiner, Hryniewicz, Hutchings and Liu results for $S^3$.

\begin{theorem}[\cite{cristofaro2023contact}]
\label{pre:two-orbit}
Let $\lambda$ be a contact form on $S^3$ with exactly two simple Reeb
orbits $\gamma_1,\gamma_2$, of actions $T_1,T_2$. Then $\lambda$
is nondegenerate, the two orbits are irrationally elliptic and form
a Hopf link, and their Seifert rotation numbers satisfy
\begin{equation}\label{main:two-orbit-identities}
 \phi_1=\frac{T_1}{T_2},\qquad
 \phi_2=\frac{T_2}{T_1},\qquad
 \vol(S^3,\lambda)=\int_{S^3}\lambda\wedge d\lambda=T_1T_2.
\end{equation}
In particular $T_1/T_2$ is irrational.
\end{theorem}

These assertions are in
\cite[Theorems 1.2, Theorem 1.5 and Corollary 1.3]{cristofaro2023contact}.
On $S^3$, the Seifert rotation number differs from a rotation number computed in an integral symplectic trivialization by an integer; see \cite[Definition 4.3 and Remark 4.4]{cristofaro2023contact}. Consequently, it determines the oriented elliptic angle of the linearized return map modulo $\Z$. Projection along the Reeb direction identifies the tangent plane to a transverse section symplectically with the contact plane and conjugates the two linearized return maps. Thus the same angle is the rotation number on the circle of oriented tangent rays.

\subsection{Annulus rigidity and the Fayad–Krikorian theorem}

We state the most important result used to obtain Theorem \ref{main:rigidity} from Theorem \ref{main:annular}. Recall that an annulus diffeomorphism has the \emph{intersection property} if every non homotopically trivial simple closed curve meets its image. Moreover, $C^s$-distances between annulus maps homotopic to the identity are computed using compatible lifts to the
universal cover $[0,1] \times \R$, with the usual componentwise maximum $C^s$-norm on a fundamental domain. In particular, when comparing $F$ with the rotation $R_\alpha$, we use the lift $\widetilde R_\alpha(r,\theta)=(r,\theta+\alpha)$ and the lift of $F$ close to $\widetilde R_\alpha$.

\begin{theorem}[Fayad--Krikorian]\label{main:FK}
Given $\sigma>0$, $\tau>1$, there are $s\in\N$ and $\eta>0$
with the following property. Let $F$ be a smooth diffeomorphism of $A=[0,1] \times S^1$, preserving its two boundary circles and homotopic
to the identity. Suppose that
\begin{enumerate}[label=(\roman*)]
 \item the rotation number on one boundary circle has a real lift
 $\alpha\in\DC(\sigma,\tau)$;
 \item $F$ has the intersection property;
 \item $F$ has only finitely many periodic points in $\operatorname{int} A$;
 \item $\|F-R_\alpha\|_{C^s(A)}<\eta$, where
 $R_\alpha(r,\theta)=(r,\theta+\alpha)$.
\end{enumerate}
Then $F$ is $C^\infty$-conjugate to $R_\alpha$ on the closed annulus.
\end{theorem}

The global annulus statement is \cite[Corollary 1]{fayad2009herman}.
We also use its local counterpart: near an invariant circle with Diophantine rotation number, either there is a smooth conjugacy to a rigid annulus rotation, or invariant circles with distinct rotation numbers accumulate on it. This is the alternative in \cite[Theorem 3]{fayad2009herman}. Its one-sided form, including a boundary circle, is given in \cite[Remark 3]{fayad2009herman}.

\begin{remark}\label{rem:1/alpha}
It is simple to check that if $\alpha\neq0$ belongs to $\DC(\sigma,\tau)$, then $1/\alpha$ belongs to $\DC(\sigma',\tau)$ for some $\sigma'>0$ depending on
$\alpha,\sigma,\tau$.
\end{remark}

We shall use Theorem \ref{main:FK} for the blown-up first-return map. For this, we check that area-preserving maps that fix the boundary circles on the annulus always have the intersection property.

\begin{lemma}\label{lem:intersection}
    Let $F \colon [0,1] \times S^1 \to [0,1] \times S^1$ be a diffeomorphism preserving the two boundary circles. Suppose $F$ preserves a smooth area form $\sigma$ on the interior and $\int_{(0,1) \times S^1} \sigma< \infty$. Then $F$ has the intersection property.
\end{lemma}

\begin{proof}
    The claim is clear for the boundary circles. Let $C \subset (0,1) \times S^1$ be a non homotopically trivial simple closed curve. Let $A_C, A_{F(C)}$ be the regions between the lower boundary $\{0\} \times S^1$ and $C$ and $F(C)$, respectively. Since $F$ preserves the boundary components, $A_{F(C)} = F(A_C)$. Then, we have
    $$\int_{A_C} \sigma = \int_{F(A_C)} \sigma = \int_{A_{F(C)}} \sigma.$$
    Let $\alpha$ be a primitive of $\sigma$. By Stokes' Theorem we must have
    $$\int_C \alpha = \int_{F(C)} \alpha.$$
    If $C \cap F(C) = \emptyset$, they would bound a compact region $X \subset (0,1) \times S^1$. Applying Stokes' Theorem again gives
    $$0< \int_X \sigma = \left \vert \int_C \alpha - \int_{F(C)} \alpha \right \vert = 0,$$
    which is a contradiction.
    \end{proof}

\section{Controlled sections and Fayad--Krikorian hypotheses}\label{sec:hypotheses}

In this section, we denote $\lambda_E = \lambda_0|_{\partial E(a,b)}$ and by $D_0 = \overline{\{z_2\neq0,\ \arg z_2=0\}} \subset \partial E(a,b)$ the standard disk like global surface of section bounded by the coordinate orbit $K_1$.

\begin{lemma}\label{lem:hypotheses}
Suppose that $a/b \notin \mathbb{Q}$. There exists a $C^\infty$-neighborhood $\mathcal V$ of $\lambda_E$ in the space of smooth contact forms on $\partial E(a,b)$ with the following
property. For every $\lambda\in\mathcal V$ with exactly two simple Reeb orbits, we have 
\begin{enumerate}[label=\roman*)]
    \item The two simple Reeb orbit $\gamma_{1,\lambda}, \gamma_{2,\lambda}$ converge in $C^\infty$ to the coordinate orbits $K_1, K_2 \subset E(a,b)$ when $\lambda \to \lambda_E$, respectively. Their actions $T_{1,\lambda}$ and $T_{2,\lambda}$ converge to $a$ and $b$, respectively. \label{lem:i)}

\item There exists a diffeomorphism $\Phi_\lambda \colon \partial E(a,b) \to \partial E(a,b)$ such that $\Phi_\lambda(K_j)=\gamma_{j,\lambda}, \ j=1,2$. These diffeomorphisms can be chosen so that
$\Phi_\lambda\to\mathrm{id}_{\partial E(a,b)}$ in $C^\infty$ as $\lambda\to\lambda_E$. \label{lem:ii)}

\item The image of the standard page $D_\lambda = \Phi_\lambda\left(D_0\right)$ is a disk-like global surface of section bounded by $\gamma_{1,\lambda}$ which $\gamma_{2,\lambda}$ meets at exactly one point $p_\lambda$. Moreover, the first-return
map $f_\lambda$ and first-return time $\tau_\lambda$ extend smoothly to the closed disk, and $f_\lambda(p_\lambda)=p_\lambda, \
    \tau_\lambda(p_\lambda)=T_{2,\lambda}$. \label{lem:iii)}
    
\item \label{lem:iv)} Blowing up $p_\lambda$ and using $\Phi_\lambda$ to identify the resulting annulus with the model annulus $A=[0,1]\times S^1$ gives a smooth diffeomorphism $F_\lambda:A\to A$ preserving each boundary component and homotopic to the identity. Take $\{0\} \times S^1$ to be the circle replacing $p_\lambda$, and write $R_\beta(r,\theta)=(r,\theta+\beta)$, where $S^1=\mathbb R/\mathbb Z$.

For every integer $s\geq1$ there is an integer $k=k(s)$ such that,
for every $\varepsilon>0$, there is a $\delta>0$ for which
\begin{equation}\label{eq:k(s)tos}
    \|\lambda-\lambda_E\|_{C^k(\partial E(a,b))}<\delta \quad\Longrightarrow\quad \|F_\lambda-R_{b/a}\|_{C^s(A)}<\varepsilon.
\end{equation}
Choose the lift of $F_\lambda$ close to the model lift
$(r,\theta)\mapsto(r,\theta+b/a)$, and let $\alpha_\lambda$ be
its real rotation number on $\{0\} \times S^1$. Then
$$
    \alpha_\lambda=\frac{T_{2,\lambda}}{T_{1,\lambda}}  \to \frac ba,
    \quad \text{and} \quad \|F_\lambda-R_{\alpha_\lambda}\|_{C^s(A)}
       \leq 2\|F_\lambda-R_{b/a}\|_{C^s(A)}.$$

\end{enumerate}
\end{lemma}

\begin{proof}
    Note that the linearized Poincaré return maps for the orbits $K_1, K_2$ have eigenvalues $e^{\pm2\pi i a/b}$ and $e^{\pm2\pi i b/a}$, respectively, neither of which is $1$. Fix small transverse disks to these orbits. Applying the implicit function theorem to the fixed point equations for the local Poincaré maps gives the two simple Reeb orbits $\gamma_{j,\lambda}$. They are disjoint and their parametrizations and actions converge to those of $K_j$ in the $C^k$ topology, for a given $k$, if $\lambda \to \lambda_E$ in a sufficiently large differentiability class. Indeed, the map $\lambda\mapsto R_\lambda$ is a smooth expression in $\lambda$ and its first derivatives on the open set of contact forms. Moreover, local return maps and their return times depend continuously on the vector field in each finite $C^k$ topology needed here. This proves \ref{lem:i)}.

    Fix disjoint tubular coordinates $(t,w) \in S^1 \times \mathbb{C}$ around $K_j$. Then, sufficiently close Reeb orbits for $\lambda$ can be seen as graphs $w = q_{j,\lambda}(t)$. A cutoff extension of the translation $(t,w)\mapsto(t,w+q_{j,\lambda}(t))$ gives an ambient diffeomorphism $\Phi_\lambda$, equal to the identity away from the two tubes, that maps $\gamma_j$ onto $\gamma_{j,\lambda}$. For every integer $r>0$, in the tubular coordinates, we have
 $$\|\Phi_\lambda-\mathrm{id}\|_{C^r}
 \leq C_{r}\max_{j=1,2}\|q_{j,\lambda}\|_{C^r},$$
 for some constant $C_r$ depending on $r$ and the cutoff extension. In this case, $X_\lambda=\Phi_\lambda^*R_\lambda$ is tangent to the fixed link $K_1 \sqcup K_2$ and is close to $X_0=R_{\lambda_E}$.

By \cite[Corollary~1.10 and Remark~1.14]{cristofaro2023contact},
each orbit bounds a disk-like global surface of section whose return
map extends smoothly to the boundary. To obtain the estimate in~\ref{lem:iv)}, we verify that the particular disk $D_\lambda = \Phi_\lambda(D_0)$ has this property.

Blowing up $\partial E(a,b)$ along the binding $K_1$, the function $\vartheta=\arg(z_2)/(2\pi)$ extends to a smooth circle-valued coordinate. The vector fields $X_\lambda$ lift to vector fields $\widehat X_\lambda$ converging to the lift $\widehat X_0$ of $R_{\lambda_E}$. Indeed, consider
$$X_\lambda(t,w) = (A_\lambda(t,w),B_\lambda(t,w))$$
in tubular coordinates around $K_1$ with $w=z_2$. Then, since $X_\lambda$ is tangent to $K_1$, we must have $B_\lambda(t,0) = 0$. In this case, we can write 
$$B_\lambda(t,\rho v) = \rho C_\lambda(t,\rho,v), \quad \text{for} \quad C_\lambda(t,\rho,v) = \int_0^1 D_w B_\lambda(t,s\rho v)[v] \ ds,$$
for $w=\rho v$ with $\vert v \vert = 1$. Thus, the lifted vector field equations are 
$$\begin{cases}
    \dot{t} = A_\lambda(t,\rho v), \\ \dot{\rho} = \rho \langle v, C_\lambda \rangle, \\ \dot{v} = C_\lambda - \langle v, C_\lambda \rangle v.
\end{cases}$$
So we have smoothness of $\widehat X_\lambda$ up to $\rho = 0$.

Since we have $d\vartheta(\widehat X_0) = 1/b>0$, we can shrink $\mathcal{V}$ if necessary to ensure $d\vartheta(\widehat X_\lambda)>0$ on the blown-up manifold. For the normalized vector field $Z_\lambda = \widehat X_\lambda/(d\vartheta(\widehat X_\lambda))$, the fiber $\widehat D = \{\vartheta = 0\}$ is a global surface of section and its return map is the time-one map of $Z_\lambda$.  The
return time for $\widehat X_\lambda$ is the integral of $1/d\vartheta(\widehat X_\lambda)$ along this unit-time segment. In particular, both the map and the return time are smooth up to the boundary.

Note that $(|z_2|,\arg z_1)$ are smooth coordinates on the page near the binding and hence, blow-down identifies $\widehat D$ and $D_0$ smoothly. Transporting by $\Phi_\lambda$ therefore gives the asserted global section $D_\lambda$. The second coordinate orbit meets $D_0$ once, so its continuation meets $D_\lambda$ once, with first-return time $T_{2,\lambda}$. This proves~\ref{lem:iii)}.

Moreover, by construction the return maps fix $p_0 = D_0 \cap K_2$ and converge smoothly to the model return map on $D_0$. Indeed, this follows from the continuous dependence of the time-one map on $Z_\lambda$. Their lifts to the real blow-up at $p_0$ also converge smoothly as we discussed in Section \ref{sec:blowup}.

In coordinates $(r,\theta) \in A$, one turn of $z_2$ takes time $b$, during which $z_1$ makes $b/a$ turns. The model lift is therefore $R_{b/a}$. For fixed $s$, orbit
continuation, pullback, lifting, and the time-one flow each require only finitely many derivatives of $\lambda$. Their composition gives the $C^{k(s)}$-to-$C^s$ estimate in \eqref{eq:k(s)tos}. We note that $k(s) = s+4$ suffices.

Set $e=\|F_\lambda-R_{b/a}\|_{C^0(A)}$ and write
$F_\lambda(0,\theta)=(0,g_\lambda(\theta))$ for the chosen lift. Then
$$\left|g_\lambda(\theta)-\theta-\frac ba\right|\leq e$$
for every $\theta\in\R$. Averaging over iterates gives 
$$\left|\frac{g_\lambda^n(\theta)-\theta}{n}
-\frac ba\right|\leq e$$
and letting $n\to\infty$ yields $|\alpha_\lambda-b/a|\leq e$.
Therefore, we have
$$\|F_\lambda-R_{\alpha_\lambda}\|_{C^s(A)} \leq \|F_\lambda-R_{b/a}\|_{C^s(A)}+|\alpha_\lambda-b/a|  \leq 2\|F_\lambda-R_{b/a}\|_{C^s(A)}.$$ 
The action on the inner boundary is the action of $Df_\lambda(p_\lambda)$ on oriented tangent rays. Its rotation number modulo $\mathbb Z$ is therefore the Seifert rotation number of $\gamma_{2,\lambda}$ modulo $\mathbb Z$. By Theorem \ref{pre:two-orbit}, the latter is $T_{2,\lambda}/T_{1,\lambda}$ modulo $\mathbb Z$. Since both real numbers converge to $b/a$, they must agree after shrinking $\mathcal V$. Moreover, since the disk return map preserves the page area form near $p_\lambda$, its derivative is orientation preserving. Hence $F_\lambda|_B$ has degree $+1$ and is homotopic to $\mathrm{id}_B$, for $B = \{0\} \times S^1 \subset A$. Since $B$ is a deformation retract of $A$, it follows that $F_\lambda$ is homotopic to $\mathrm{id}_A$.
\end{proof}

\section{Action-angle coordinates and contactomorphism away from the orbits}\label{sec:actionangle}
We obtain global action--angle coordinates where the invariant section circles give an action coordinate directly from the suspension. For a general Reeb--Liouville theorem near regular invariant tori, see \cite[Theorem 2.2]{geiges2024bott}. The construction below also determines the action interval and the constant in the affine action curve. 

\begin{proposition}
\label{norm:proposition}
Let $D$ be a smooth disk-like global surface of section for the Reeb flow on a closed contact three-manifold $(Y,\lambda)$. Assume that its boundary parametrizes a simple orbit $\gamma_1$ once, with
action $T_1$.  Suppose that the first return map $f$ has a fixed point
$x_0\in\operatorname{int}D$, corresponding to a simple orbit $\gamma_2$
of action $T_2$ which intersects $D$ exactly once.  Write $\widehat D$ for
the oriented real blow-up of $D$ at $x_0$.

Assume that there is a smooth conjugacy between the blown-up first return map and an irrational rotation on the closed annulus
$$ \widehat f\circ\widehat H=\widehat H\circ R_\alpha,
 \qquad R_\alpha(r,\theta)=(r,\theta+\alpha),
 \qquad \alpha\in\mathbb R\setminus\mathbb Q,$$
where $\widehat H:[0,1]\times S^1 \to \widehat D$
preserves the two ends, sends $\{0\}\times S^1$ to the exceptional circle, and has degree $+1$ on angular circles.  Orient the source annulus so that the pullback of $d\lambda|_D$ is positive in its interior.
Then there is a diffeomorphism
$$ \mathcal E:(0,T_1)\times\mathbb T^2
       \to Y\setminus(\gamma_1\cup\gamma_2)$$
such that
\begin{equation}
 \mathcal E^*\lambda
       =I\,d\varphi_1+(T_2-\alpha I)\,d\varphi_2.
 \label{norm:normal-form}
\end{equation}
Here $\alpha$ can be any real lift of the angle of the conjugate rotation.
\end{proposition}

\begin{proof}
    Let $H = B_D \circ \widehat{H} \colon [0,1] \times S^1 \to D$ be the blow-down of $\widehat H$. Its restriction to the interior $(0,1) \times S^1$ is a diffeomorphism onto $\operatorname{int}D \setminus \{x_0\}$.  We denote $\beta = \lambda|_D$. For 
    $$\Omega = H^*d\beta = a(r,\theta) \ dr \wedge d\theta,$$ we have
    \begin{align*}
        R_\alpha^*\Omega  &=(H\circ R_\alpha)^*d\beta \\ &=H^*f^*d\beta =\Omega.
    \end{align*}
    where we use the conjugacy and the fact that the first return map $f$ preserves the area form $d\beta$. Since $\alpha$ is irrational, we have $a(r,\theta) = a(r)$. Orientation gives $a(r) >0$ for $r \in (0,1)$.

    Let $D_r \subset D$ be the closed disk enclosed by the curve $C_r = H(\{r\} \times S^1)$. We define
    $$I(r) = \int_{D_r} d\beta = \int_{C_r} \beta.$$
    Note that $I^\prime(r) = a(r) >0$ and that the disks $D_r$ collapse to the point $x_0$ as $r \to 0$. On the other hand, the disks $D_r$ exhaust $\operatorname{int}D$ when $r\to 1$. In this case, we have
    $$\lim_{r\to 0} I(r) = 0, \quad \text{and} \quad \lim_{r \to 1} I(r) = \int_{D} d\beta = \int_{\gamma_1} \lambda = T_1.$$
    Therefore, $I\colon (0,1) \to (0,T_1)$ is an increasing diffeomorphism which extends smoothly to $[0,1]$.

    We denote $\beta_H = H^*\beta$. Since
    $$d\beta_H = \Omega = I^\prime(r) \ dr \wedge d\theta,$$
    the $1$-form $\beta_H - I \ d\theta$ is closed. Its integrals over angular circles vanish and hence it must be exact on $(0,1) \times S^1$. Since $H$ extends to the closed annulus, this form extends smoothly there. Therefore, there exists a smooth function $U \in C^\infty([0,1] \times S^1)$ such that
    \begin{equation}\label{eq:functionU}
        dU = \beta_H - I \ d\theta.
    \end{equation}
    Moreover, $H$ is constant on $\{0\} \times S^1$ and $I(0) = 0$ which gives that $U(0,\theta)$ is constant. We normalize $U(0,\theta) = 0$.

Let $\tau_H=\tau\circ H$. Pulling back
\eqref{eq:return-identity} by $H$ and using
\eqref{eq:functionU}, we obtain
\[
    d\tau_H
    =R_\alpha^*\beta_H-\beta_H
    =d(U\circ R_\alpha-U),
\]
where we used that $R_\alpha^*(I\,d\theta)=I\,d\theta$.
Since $(0,1) \times S^1$ is connected, there exists a constant $c\in\R$ such that
\begin{equation}\label{eq:tauH}
    \tau_H=U\circ R_\alpha-U+c.
\end{equation}

Since $\gamma_2$ intersects $D$ exactly once and transversely at the point $x_0$, the first return time is smooth near $x_0$ and $\tau(x_0) = T_2$. Taking $r \to 0$ in \eqref{eq:tauH} yields
    \begin{equation}\label{eq:constantc}
        c = (U \circ R_\alpha - U)(0,\theta) + c = \lim_{r\to 0} \tau_H = T_2 >0,
    \end{equation}
    
By Section~\ref{sec:suspensions}, the complement $Y\setminus(\gamma_1\cup\gamma_2)$ can be identified with the suspension of $R_\alpha$ with roof function $\tau_H$.
In the covering coordinates $(r,\theta,t)\in (0,1) \times S^1 \times\R$,
the contact form is given by
$$dt+\beta_H=dt+I\,d\theta+dU,$$
and the group of deck transformations is generated by
\begin{equation*}
    (r,\theta,t) \mapsto (r,\theta+\alpha,t-\tau_H(r,\theta)).
\end{equation*}
Introducing the coordinate $s = t + U(r,\theta)$ makes the contact form become $ds + I\ d\theta$. Moreover, from \eqref{eq:tauH} and \eqref{eq:constantc} the generator of the group of deck transformations takes the form
\begin{equation}\label{eq:deck}
(r,\theta,s) \mapsto (r,\theta+\alpha, s - T_2).
\end{equation}
Finally, the functions
\begin{equation}\label{eq:anglecoordinates}
    \varphi_1 = \theta + \frac{s \alpha}{T_2} \mod \Z, \quad \text{and} \quad \varphi_2 = \frac{s}{T_2} \mod \Z
\end{equation}
are invariant under the deck transformation and give global angular coordinates. Indeed, given $(I,\varphi_1,\varphi_2)$, choose a real lift
$\widetilde\varphi_2$ of $\varphi_2$ and set
$$ r=I^{-1}(I),\quad s=T_2\widetilde\varphi_2,\quad
    \theta=\varphi_1-\alpha\widetilde\varphi_2
    \mod{\Z}.$$
Different choices of the lift give representatives of the
same suspension class by \eqref{eq:deck}.

So the inverse coordinate map $\mathcal{E}\colon (0,T_1) \times \mathbb{T}^2 \to Y \setminus (\gamma_1 \cup \gamma_2)$ is such that
$$\mathcal{E}^*\lambda = ds + I \ d\theta = I \ d\varphi_1 + (T_2 - \alpha I) \ d\varphi_2.$$
Finally, replacing $\alpha$ by $\alpha+k$, with $k\in\Z$,
does not change $R_\alpha$ and replaces $\varphi_1$ by
$\varphi_1+k\varphi_2$. Thus any real lift of the rotation
angle can be used in \eqref{norm:normal-form}.
\end{proof}

As an immediate consequence, we get the strict contactomorphism with the irrational ellipsoid away from the binding orbits.

\begin{corollary}\label{cor:awayfromorbits}
    In the setting of Proposition \ref{norm:proposition}, suppose that $Y=S^3$ and that $\gamma_1,\gamma_2$ are the only two simple Reeb orbits. Then there is a strict contactomorphism
$$\Phi_0:S^3\setminus(\gamma_1\cup\gamma_2)
       \longrightarrow
       \partial E(T_1,T_2)\setminus(K_1\cup K_2),
 \qquad \Phi_0^*\lambda_0=\lambda.$$
Here $K_1=\{z_2=0\}\cap\partial E(T_1,T_2)$ corresponds to $\gamma_1$, and $K_2=\{z_1=0\}\cap\partial E(T_1,T_2)$ corresponds to $\gamma_2$.
\end{corollary}

\begin{proof}
    We fix the real lift of the rotation angle.  Let $\phi_2$ denote the Seifert rotation number of $\gamma_2$.  The action--rotation identity
for two-orbit contact forms on $S^3$ in Theorem \ref{pre:two-orbit} gives  $\phi_2=\frac{T_2}{T_1}$.
Since the angle $\alpha$ agrees with $\phi_2$ modulo $\mathbb Z$, we can and do choose the lift $\alpha = T_2/T_1$.

Proposition \ref{norm:proposition} now gives the expression
$$
 \mathcal E^*\lambda
       =I\,d\varphi_1+
          T_2\left(1-\frac{I}{T_1}\right)d\varphi_2,
       \qquad 0<I<T_1.$$
Define
\begin{equation}
 \mathcal E_0(I,\varphi_1,\varphi_2)
  =\left(
     \sqrt{\frac I\pi}\,e^{2\pi i\varphi_1},
     \sqrt{\frac{T_2}{\pi}\left(1-\frac I{T_1}\right)}
           e^{2\pi i\varphi_2}
    \right).
 \label{norm:ellipsoid-parametrization}
\end{equation}
This is a diffeomorphism from $(0,T_1)\times\mathbb T^2$ onto the complement of the coordinate orbits in $\partial E(T_1,T_2)$. It is simple to check that
$$\mathcal{E}_0^*\lambda_0 = I\,d\varphi_1+
          T_2\left(1-\frac{I}{T_1}\right)d\varphi_2 = \mathcal E^*\lambda.$$
In this case, $\Phi_0=\mathcal E_0\circ\mathcal E^{-1}$ is the required strict contactomorphism on the complement.
\end{proof}


\section{Local contact models}\label{sec:localmodel}
\subsection{Symplectic linearization}
To construct local models near the two Reeb orbits, we use the following symplectic linearization lemma.

\begin{lemma}\label{local:linearization}
Let $P$ be a smooth local diffeomorphism of a surface preserving a smooth area form $\omega$. Suppose that $p$ is an elliptic fixed point of $P$ with Diophantine rotation number and that some neighborhood of $p$ contains no other periodic points of $P$. Then, on a sufficiently small invariant disk around $p$, the map $P$ is smoothly symplectically conjugate to a rigid rotation.
\end{lemma}

\begin{proof}
By Darboux's theorem, followed by a linear symplectic
change of coordinates, we may assume that $p=0$,
$\omega=dx\wedge dy$, and
$$
P(0)=0,\qquad DP(0)[z]=e^{i\beta}z,$$
where $\beta/(2\pi)$ is Diophantine. Consider $F$ the lift of $P$ to the real oriented blow-up.

In the case of the standard disk $\D$, the construction of blow-up of section \ref{sec:prelim} is simpler. The real oriented blow-up of the closed disk $\mathbb{D}$ at the origin is the cylinder $\widetilde{\mathbb{D}}=[0,1]\times \mathbb{S}^1$, where $\mathbb{S}^1=\mathbb{R}/(2\pi\mathbb{Z})$. The circle
$\Gamma_0=\{0\}\times\mathbb{S}^1$ represents the oriented directions at the origin.
The blow-down map is given by
\[
B_D\colon \widetilde{\mathbb{D}}\longrightarrow\mathbb{D},
\qquad B_D(r,\theta)=re^{i\theta}.
\]
The lift $F$ is the unique diffeomorphism for which the following
diagram commutes
\[
\begin{array}{ccc}
[0,1]\times\mathbb{S}^1 & \xrightarrow{\;F\;} & [0,1]\times\mathbb{S}^1 \\[2pt]
\big\downarrow{\scriptstyle{B_D}} & & \big\downarrow{\scriptstyle{B_D}} \\[2pt]
\mathbb{D} & \xrightarrow{\;P\;} & \mathbb{D}
\end{array}
\]

Since $P(0)=0$, the commutative diagram implies that
$F$ preserves the circle $\Gamma_0=\{0\}\times\mathbb S^1$.
Writing $F(0,\theta)=(0,f(\theta))$, continuity of
the lift gives
\[
e^{if(\theta)}
=\lim_{r\to0^+}
\frac{P(re^{i\theta})}{|P(re^{i\theta})|}
=\frac{DP(0)[e^{i\theta}]}{|DP(0)[e^{i\theta}]|}
=e^{i(\beta+\theta)}.
\]
Thus, $F(0,\theta)=(0,\theta+\beta)$.

\textbf{Claim:} $F$ is smoothly conjugate to the rotation of angle $\beta$, that is, there exists a diffeomorphism $H$ defined on an invariant neighborhood of $\Gamma_0 \subset [0,1] \times \mathbb{S}^1$ such that

\begin{equation}\label{eq: conjugacy}
F\circ H=H\circ R_{\beta}    
\end{equation}
where $R_{\beta}(r,\theta)=(r,\theta + \beta)$.

Indeed, we shall apply \cite[Theorem 3]{fayad2009herman}. Since $F$ fixes the base circle of the cylinder and preserves area, $F$ satisfies the intersection property; cf. Lemma \ref{lem:intersection}. By \cite[Theorem 3 and Remark 3]{fayad2009herman}, either $F$ is smoothly conjugate to $R_{\beta}$ on an invariant neighborhood of the circle $\{0\}\times \mathbb{S}^1$ or this circle is accumulated by invariant circles with distinct rotation numbers on  $\widetilde{\mathbb{D}}$.

Suppose by contradiction that the second alternative holds, we fix $\Gamma_1$ one of such invariant circle and without loss of generality, we can suppose that the rotation number $\rho_0 = \mathrm{rot}(F|_{\Gamma_0})$ of $F$ over $\Gamma_0$ is strictly less than the rotation number $\rho_1$ of $F$ over $\Gamma_1$. Let $p/q$ be a rational number in $(\rho_0,\rho_1)$. Consider the map $G:\widetilde{\mathbb{D}}\rightarrow \widetilde{\mathbb{D}}$ given by
$$
G(r,\theta)=F^q(r,\theta)-(0,p)
$$
Notice that $G(0,\theta)=(0,q\beta+\theta-p)$, so the rotation number of $G$ over $\Gamma_0$ is $(q\beta-p) \mod 2\pi\mathbb{Z}$. But over $\Gamma_1$, the rotation number is $(q\rho_1-p) \mod 2\pi\Z$. Since 
$$
\rho_0=\beta<\frac{p}{q}<\rho_1,
$$
we obtain $\mathrm{rot}(G|_{\Gamma_0})<0<\mathrm{rot}(G|_{\Gamma_1})$, for a fixed lift of $G$ to the strip over the cylinder. Applying the Poincaré-Birkhoff theorem, we obtain the existence of two fixed points of $G$ in the cylinder defined by $\Gamma_0$ and $\Gamma_1$. Translating this property to the map $F$, we find two periodic points for the map $F$ in the open cylinder defined between $\Gamma_0$ and $\Gamma_1$, but this contradicts the fact that $F$ has no periodic points in the interior of the whole cylinder.

Therefore, the map $F$ must be conjugate to the rotation $R_{\beta}$ on a invariant neighborhood of $\Gamma_0$, and this proves the claim.

From now on, we work in the neighborhood of $\Gamma_0$ where $F$ is conjugate to a rotation. Writing $H(r,\theta)=(A(r,\theta),\Theta(r,\theta))$, the conjugacy in \eqref{eq: conjugacy}, the irrationality of $\beta$ and the equation $F(0,\theta)=(0,\beta+\theta)$, imply that $\Theta(0,\theta)=\theta+c$ for some constant $c$ and $\partial_rA|_{r=0}\equiv a>0$. Therefore, we can write\footnote{The first Taylor expansion does not involve $\theta$, since $H$ preserve the end $r=0$ of the cylinder $\widetilde{\mathbb{D}}$.}
$$
H(r,\theta)=\bigl(ar+ O(r^2),\ \theta+c+ O(r)\bigr).
$$
Define the time-dependent maps $U_t=H\circ R_t \circ H^{-1}$. This is a smooth family of smooth maps since it is given by a composition of smooth maps. Consider the blow-down maps $u_t=h \circ r_t \circ h^{-1}$, where $r_t(z)=e^{it}z$ is the usual rotation on the disk $\D$ and $h = B_D \circ H \circ B_D^{-1}$ is the blow-down map of the conjugacy $H$. At this point, the map $h$ need not be smooth at $z=0$.

Notice that 
\begin{equation}\label{properties of U_t}
    U_{t+s}=U_t\circ U_s,\quad u_{\beta}=P\quad \mathrm{and}\quad U_t(r,\theta)=\bigl(r+ O(r^2),\ \theta+t+ O(r)\bigr).
\end{equation}

\textbf{Claim:} The maps $(t,z)\mapsto u_t(z)$, $t\in \mathbb{R}/2\pi\Z$, are smooth at $z=0$.

Indeed, write $z=x+iy$. We prove by induction on $k$ that every derivative $B_t$ of $u_t$ of order $k$ with respect to $x$ and $y$ exists also at $z=0$, is continuous in $(t,z)$ and is smooth in polar coordinates up to
$r=0$.

For $k=0$, notice that
$$
u_t(re^{i\theta})=B_D(U_t(r,\theta)),\qquad B_D(U_t(0,\theta))=0.
$$
Since $B_D$ and $U_t$ are smooth, the right hand side is smooth in $(t,r,\theta)$ and converges to $0$ uniformly in $\theta$ as $r$ goes to $0$. Thus $u_t(z)$ is continuous at $z=0$.

Suppose that the statement holds for $k$ and let
$v(t,r,\theta)=B_t(re^{i\theta})$. Since $v(t,0,\theta)=B_t(0)$ does not depend on $\theta$, we have $\partial_\theta v(t,0,\theta)=0$. Thus, we can write
$$
\partial_\theta v(t,r,\theta)=r w(t,r,\theta),\qquad \text{for} \qquad 
w(t,r,\theta)=\int_0^1\partial_r\partial_\theta v(t,sr,\theta)\,ds.
$$
By the induction hypothesis, the integrand is smooth in $(t,r,\theta,s)$
even at $r=0$. Since we integrate over the fixed interval $[0,1]$, we
can differentiate under the integral sign as many times as we want.
Thus $w$ is smooth in $(t,r,\theta)$ up to $r=0$.

Now, for $r>0$ we have
$$
\begin{aligned}
(\partial_x B_t)(re^{i\theta})&=\cos\theta\,\partial_r v-\sin\theta\,w,\\
(\partial_y B_t)(re^{i\theta})&=\sin\theta\,\partial_r v+\cos\theta\,w.
\end{aligned}
$$
Both right hand sides are smooth in polar coordinates up to $r=0$.
From \eqref{properties of U_t}, we have $u_\beta=P$. Thus $u_{n\beta}=P^n$ for every $n\geq 1$.
Since $P^n$ is smooth at the origin, for $t=n\beta$
the values of both right hand sides at $r=0$ do not depend on $\theta$.
The angles $n\beta$ are dense in $S^1$, so by continuity the
same holds for every $t$, that is, the partial derivatives of $B_t$ in $x$ and $y$ coordinates do not depend on $\theta$ when $r=0$.

By compactness of $\mathbb{S}^1$, the convergence as $r$ goes to $0$ is uniform in $\theta$ and $t$. Thus $\partial_x B_t$ and $\partial_y B_t$ extend continuously in $(t,z)$ to $z=0$. Denote these extensions by $X_t$ and $Y_t$, respectively. It remains to show that $X_t(0)$ and $Y_t(0)$ are indeed the partial derivatives of $B_t$ at the origin.

For $z\neq 0$, applying the fundamental theorem of calculus to $s\mapsto B_t(sz)$ on $[\varepsilon,1]$ and letting $\varepsilon$ go to $0$, we obtain
$$
B_t(z)-B_t(0)=\int_0^1\bigl(xX_t(sz)+yY_t(sz)\bigr)\,ds.
$$
Taking $z=a \in \R$ and $z=ia$, respectively, we have
$$
\begin{aligned}
\frac{B_t(a)-B_t(0)}{a}&=\int_0^1 X_t(sa)\,ds\longrightarrow X_t(0),\\
\frac{B_t(ia)-B_t(0)}{a}&=\int_0^1 Y_t(isa)\,ds\longrightarrow Y_t(0)
\end{aligned}
$$
as $a$ goes to $0$, by continuity of $X_t$ and $Y_t$. Thus
$\partial_x B_t(0)=X_t(0)$ and $\partial_y B_t(0)=Y_t(0)$, as we wanted to show.

Finally, for every $m\geq 0$, $\partial_t^m v(t,0,\theta)=\partial_t^m B_t(0)$
is independent of $\theta$. Thus $\partial_t^m B_t$ is continuous in
$(t,z)$, and the same holds for $X_t$ and $Y_t$ and all their derivatives
with respect to $t$. Differentiating the integral identities above $m$ times with respect to $t$ and taking the same limits, we obtain
$$
\partial_x\partial_t^m B_t(0)=\partial_t^m X_t(0),\qquad \text{and} \qquad 
\partial_y\partial_t^m B_t(0)=\partial_t^m Y_t(0).
$$
Therefore, all mixed derivatives of $(t,z)\mapsto u_t(z)$ exist and are
continuous at $z=0$, which proves the claim.

Now we construct the conjugation between $P$ and $r_{\beta}$ on the disk $\D$. Let $k:V \rightarrow \D$ be defined by
$$k(z)=\frac1{2\pi}\int_0^{2\pi}e^{-it}u_t(z)\,d t$$
on the invariant neighborhood $V$ obtained by blowing down the invariant collar neighborhood. 

Differentiate under the integral sign, we obtain $Dk(0)=\mathrm{Id}_{\R^2}$. Also, a simple change of variable shows that $k(u_sz)=e^{is}k(z)$. In particular, for $s=\beta$ this implies 
\begin{equation}\label{eq: u}
k \circ P=r_\beta \circ k.
\end{equation}
By the inverse function theorem, $k$ is a diffeomorphism in a neighborhood of the origin. We consider the coordinate $w=k(z)$. Write the area form in the disk $\D$, $(k^{-1})^*\omega$ as
$$
(k^{-1})^*\omega=\rho(w)\,d x\wedge dy
$$

The RHS above is therefore invariant by irrational rotation by the equation \eqref{eq: u}, but any rotation preserves $dx\wedge dy$, so the function $\rho$ is invariant under all rotations. Moreover, the function $\rho$ is positive, since $k$ is an orientation-preserving diffeomorphism.

Now we construct another diffeomorphism, $\kappa$ from a neighborhood of the origin such that $\kappa^*\omega=\rho\omega$ and commutes with all rotations. 

Since $\rho$ is radial, we can define
\[
\kappa(w)=w\sqrt{2\int_0^1 s\rho(sw)\,ds}.
\]
Clearly, $\kappa$ is smooth and commutes with every rotation.
Moreover, $D\kappa(0)=\sqrt{\rho(0)}\,\mathrm{Id}$, so $\kappa$
is a local diffeomorphism at the origin. In polar coordinates,
we have
\[
\kappa(r,\theta)=(R(r),\theta),\qquad
R(r)^2=2\int_0^r u\rho(u)\,du.
\]
Differentiating, we obtain $R(r)R'(r)=r\rho(r)$. Therefore,

\begin{align*}
\kappa^*(dx\wedge dy)
&=R(r)R'(r)\,dr\wedge d\theta\\
&=\rho(r)r\,dr\wedge d\theta\\
&=\rho\,dx\wedge dy.
\end{align*}
Consequently, $\phi=\kappa\circ k$ satisfies
\[
\phi^*(dx\wedge dy)=\omega,\qquad
\phi\circ P=r_\beta\circ\phi.
\]
The inverse image under $\phi$ of a sufficiently small
round disk centered at the origin is the required
invariant disk.
\end{proof}

\subsection{Lifting a symplectic conjugacy}
We prove that a symplectic conjugacy between two Poincaré maps on small invariant transverse disks lifts to a strict contactomorphism between neighborhoods of the two center orbits.

\begin{lemma}\label{local:strict-lift}
Let $(Y,\lambda)$ and $(Y_0,\lambda_0)$ be contact three-manifolds,
and let $\gamma\subset Y$ and $\gamma_0\subset Y_0$ be simple Reeb orbits of the same period $T$. We denote by $P,P_0$ the corresponding Poincar\'e maps on small invariant transverse disks $D,D_0$ centered at $p \in \gamma$ and $p_0 \in \gamma_0$, respectively. Suppose
$$ \psi:(D,d\lambda|_D)\to(D_0,d\lambda_0|_{D_0})$$
is a symplectic conjugacy, $\psi \circ  P= P_0 \circ\psi$, sending center to center.
Then, after a smooth change of time coordinate in the suspension, $\psi$ lifts to a strict contactomorphism $\Psi$ between neighborhoods of $\gamma$ and $\gamma_0$ such that $\Psi(\gamma) = \gamma_0$.
\end{lemma}

\begin{proof}
Write $\beta=\lambda|_D$ and $\beta_0=\lambda_0|_{D_0}$. Since $\psi$ is a symplectic map, the $1$-form $\psi^*\beta_0-\beta$ is closed, therefore, there exists a smooth function $F \colon D \to \R, \ F(p) = 0$, such that 
\begin{equation}\label{eq:dF}
\psi^*\beta_0-\beta=d F.
\end{equation}
If $\tau,\tau_0$ denote the corresponding first return times, it is simple to check that
$$ d(\tau_0\circ\psi-\tau) =d(F\circ P-F).$$
Indeed, we have $P^*\beta - \beta = d\tau$ and $P_0^*\beta_0 - \beta_0 = d\tau_0$. Moreover, both functions vanish at the center since the orbits have the same period. Hence
\begin{equation}\label{local:roof-coboundary}
 \tau_0\circ\psi-\tau=F\circ P-F.
\end{equation}
It follows from \eqref{local:roof-coboundary} that the map
 $$\Psi([x,t])=[\psi(x),t-F(x)]_0$$
is well defined on the suspensions. Its smooth inverse is given by
$$\Psi^{-1}([y,s]_0) =[\psi^{-1}(y),s+F(\psi^{-1}(y))].$$
Further, by \eqref{eq:dF} we have
$$\Psi^*(d t+\beta_0)= d t-d F+\psi^*\beta_0 =d t+\beta.$$
Finally, since $F(p) = 0$, we have $\Psi([p,t])=[p_0,t]_0$. So it is the desired strict contactomorphism.
\end{proof}

\subsection{Model for the two orbit neighborhoods}
Using Lemma \ref{local:linearization} and Lemma \ref{local:strict-lift} we prove that, when the action ratio is Diophantine, neighborhoods of the
coordinate orbits of the corresponding irrational ellipsoid provide
local models for the two Reeb orbits.

\begin{proposition}\label{local:neighborhoods}
Let $\lambda$ be a contact form on $S^3$ with exactly two simple Reeb orbits $\gamma_1,\gamma_2$ of actions $T_1,T_2$. Suppose $T_1/T_2$ is Diophantine. Let $K_j$ be the corresponding coordinate orbit of $\partial E(T_1,T_2)$. There are local strict contactomorphisms
\begin{equation}\label{local:models}
 \Psi_j:(N_j,\lambda)\longrightarrow(V_j,\lambda_0),\qquad
 \Psi_j(\gamma_j)=K_j,\quad j=1,2,
\end{equation}
between neighborhoods of these orbits.
\end{proposition}

\begin{proof}
    By Theorem \ref{pre:two-orbit}, the Seifert rotation numbers are $\phi_1 = T_1/T_2$ and $\phi_2 = T_2/T_1$, hence, Diophantine numbers. Fix $j\in\{1,2\}$ and let $P_j$ denote the local Poincar\'e map on a small transverse disk centered at a point of $\gamma_j$. Since there is no third simple Reeb orbit, $P_j$ has no periodic points other than its elliptic fixed point. Moreover, the rotation number of $DP_j$ at the center is $\phi_j$ modulo $\Z$. Therefore, by Lemma~\ref{local:linearization}, on a smaller invariant disk, $P_j$ is smoothly symplectically conjugate to the rotation $z\mapsto e^{2\pi i\phi_j}z$.

    On the other hand, the Poincaré maps at the coordinate orbits $K_j$ are given by the same rotations in suitable coordinates. The Seifert rotation numbers agree with $\phi_1$ and $\phi_2$. In particular, the local Poincaré maps at $\gamma_j$ and $K_j$ are symplectically conjugate by a map identifying their centers. Since both orbits have period $T_j$, Lemma \ref{local:strict-lift} gives the required strict contactomorphisms $\Psi_j$ between neighborhoods of the orbits $\gamma_j$ and $K_j$ satisfying $\Psi_j(\gamma_j) = K_j$.
\end{proof}

\section{Proofs of the main results}\label{sec:proofs}

We construct the global strict contactomorphism by gluing the map $\Phi_0$ on the orbits complements given in Corollary \ref{cor:awayfromorbits} to the local maps $\Psi_j$ given in Proposition \ref{local:neighborhoods}.

\begin{proof}[Proof of Theorem~\ref{main:annular}]
Let $D$ be a disk-like global surface of section as in the hypothesis. By Theorem~\ref{pre:two-orbit}, the two Reeb orbits form a Hopf link. Since all intersections of $\gamma_2$ with $\operatorname{int} D$ are positive and $\operatorname{lk}(\gamma_1,\gamma_2)=1$, the orbit $\gamma_2$ meets $D$ in exactly one point. This point is fixed by the first return map and has first return time $T_2$. Any other periodic point in $\operatorname{int} D$ would give a third simple Reeb orbit.

Let $\widehat D$ be the blow-up of $D$ at this fixed point. By hypothesis, the lifted return map is smoothly conjugate to a rigid rotation on $\widehat D$. The rotation angle is irrational, since the open annulus contains no periodic points. We may arrange that the conjugacy sends $\{0\}\times S^1$ to the exceptional circle and that the conjugacy has angular degree $+1$. Indeed, we can precompose with $(r,\theta) \mapsto (1-r,\theta)$ to exchange the ends or with $(r,\theta) \mapsto (r,-\theta)$ to change the sign of the degree. Thus we are in the setting of Proposition~\ref{norm:proposition}, and Corollary~\ref{cor:awayfromorbits} gives a strict contactomorphism
$$ \Phi_0 \colon (S^3\setminus(\gamma_1\cup\gamma_2),\lambda) \to (\partial E(T_1,T_2) \setminus(K_1\cup K_2),\lambda_0).$$

Since $T_1/T_2$ is Diophantine, Proposition~\ref{local:neighborhoods}
gives strict contactomorphisms
$$
 \Psi_j:(N_j,\lambda)\longrightarrow(V_j,\lambda_0), \quad \Psi_j(\gamma_j)=K_j.$$
We may and do take $V_1,V_2$ to be disjoint coordinate solid tori. Our next step is to modify
$\Phi_0$ near each end so that it agrees there with $\Psi_j$.

Fix $j$ and set $g=\Phi_0\circ\Psi_j^{-1}$ on $V_j\setminus K_j$. In action--angle coordinates on $\partial E(T_1,T_2) \setminus(K_1\cup K_2)$, we write
$$\lambda_0=I\,d\theta_1+J(I)\,d\theta_2, \quad J(I)=T_2\left(1-\frac{I}{T_1}\right).$$
Since $g$ is a strict contactomorphism, it commutes with the Reeb flow. This flow is dense in the coordinate torus action because $T_1/T_2$ is irrational. The domain of $g$ is invariant under this action, so $g$ commutes with every coordinate rotation. In particular, $g_*\partial_{\theta_1}=\partial_{\theta_1}$. Since $\lambda_0(\partial_{\theta_1})=I$, we have
$$I = \lambda_0(\partial_{\theta_1}) = (g^*\lambda_0)(\partial_{\theta_1}) = I\circ g.$$
Thus $g$ acts on each action torus by a translation:
$$ g(I,\theta_1,\theta_2) =\bigl(I,\theta_1+u_1(I),\theta_2+u_2(I)\bigr).$$
The shifts admit smooth real-valued lifts because $I$ ranges over an interval contained in $(0,T_1)$. Moreover, we have
$$g^*\lambda_0 = (Iu_1^\prime(I) + J(I)u_2^\prime(I)) \ dI + I \ d\theta_1 + J(I) \ d\theta_2$$
and hence, comparing the coefficients of $dI$ gives
\begin{equation}\label{eq:vanishing}
    Iu_1'+Ju_2'=0.
\end{equation}

Now we choose a smooth cutoff function $\chi(I)$ equal to $1$ near $K_j$ and equal to $0$ near the outer boundary of $V_j$. Set $H(I)=-\chi(I)(Iu_1(I)+J(I)u_2(I))$ on $V_j\setminus K_j$ and extend it by zero to the rest of $(0,T_1)$. Since $IJ'-J=-T_2 \neq 0$, the linear system
$$\begin{cases}
 Iw_1+Jw_2=H,\\ w_1+J'w_2=H'\end{cases}$$
has a unique smooth solution $(w_1,w_2)$. Differentiating the first equation and subtracting the second gives
$Iw_1'+Jw_2'=0$. Thus, the translation
$$\eta_j(I,\theta_1,\theta_2) =\bigl(I,\theta_1+w_1(I),\theta_2+w_2(I)\bigr)$$
is also a strict contactomorphism. Where $\chi=1$, we have
$$H'= -(u_1+Iu_1^\prime+J^\prime u_2 + Ju_2^\prime) = -u_1-J'u_2,$$
using \eqref{eq:vanishing}, and so uniqueness gives $(w_1,w_2)=(-u_1,-u_2)$. Thus $\eta_j=g^{-1}$ near $K_j$. Further, outside $V_j$, both shifts vanish.

The two corrections $\eta_1, \eta_2$ have disjoint supports. Consequently, since $\eta_j = g^{-1}$ near $K_j$, the composition $\eta_1\circ\eta_2\circ\Phi_0$ agrees with $\Psi_j$ on a punctured neighborhood of each $\gamma_j$. Extending via $\Psi_j$ across the two orbits gives a smooth diffeomorphism $\Phi:S^3\to \partial E(T_1,T_2)$ satisfying $\Phi^*\lambda_0=\lambda$.
\end{proof}

Now, the proof of Theorem \ref{main:rigidity} follows from Theorem \ref{main:annular}, Lemma \ref{lem:hypotheses} and Theorem \ref{main:FK}.

\begin{proof}[Proof of Theorem~\ref{main:rigidity}]
We use the identification $\jmath_{a,b}:S^3\to\partial E(a,b)$ and label the two simple Reeb orbits $\gamma_1, \gamma_2$ as in Lemma~\ref{lem:hypotheses}. Let $s \in \N$ and $\eta>0$ be the constants in Theorem~\ref{main:FK} for the prescribed class $\DC(\sigma,\tau)$.

First suppose that $\alpha:=T_2/T_1\in\DC(\sigma,\tau)$. Lemma~\ref{lem:hypotheses} gives a disk-like global surface of section bounded by $\gamma_1$ and meeting $\gamma_2$ at a single
point $p_\lambda$. Blowing up $p_\lambda$ gives a diffeomorphism $F_\lambda$ of the closed annulus whose rotation number on the exceptional circle has real lift $\alpha$. By part~\ref{lem:iv)}
of Lemma \ref{lem:hypotheses}, we may choose a neighborhood $\mathcal U_1$ of
$\lambda_{a,b}$ such that
$$\|F_\lambda-R_\alpha\|_{C^s(A)} \leq 2\|F_\lambda-R_{b/a}\|_{C^s(A)}<\eta.$$

The map $F_\lambda$ preserves both boundary circles and is homotopic
to the identity. It has no periodic points in the open annulus,
since any such point would give a third simple Reeb orbit. Lemma~\ref{lem:intersection} gives the intersection property. Theorem~\ref{main:FK} now yields
a smooth conjugacy of $F_\lambda$ to $R_\alpha$ on the closed
annulus. Since $T_1/T_2=1/\alpha$ is also Diophantine, Theorem~\ref{main:annular} gives the
desired strict contactomorphism.

If $T_1/T_2\in\DC(\sigma,\tau)$, we interchange the two complex
coordinates and apply the same argument with $\gamma_2$ as the
binding. This gives a neighborhood $\mathcal U_2$ of $\lambda_{a,b}$
and a strict contactomorphism to $\partial E(T_2,T_1)$. The coordinate
interchange preserves the Liouville form and identifies this target
with $\partial E(T_1,T_2)$. Taking $\mathcal U=\mathcal U_1\cap\mathcal U_2$ proves the theorem.
\end{proof}

Finally, Corollary \ref{main:lens-rigidity} follows by lifting the contact form to $S^3$ via the quotient map $\pi$, using Theorem \ref{main:rigidity} and descending the equivariant strict contactomorphism.

\begin{proof}[Proof of Corollary \ref{main:lens-rigidity}]
We set $\widetilde\lambda=\pi^*\lambda$, for the quotient map $\pi \colon S^3 \to L(p,q)$. By \cite[Corollary~1.3 and proof of Theorem~1.5(b)]{cristofaro2023contact}, each $\gamma_j$ is a generator in $\pi_1(L(p,q))$. Hence, its full preimage is a single simple orbit $\widetilde\gamma_j$ of period $pT_j$. Every Reeb orbit on $(S^3,\widetilde\lambda)$ projects to a Reeb orbit on $(L(p,q),\lambda)$, so $\widetilde\gamma_1,\widetilde\gamma_2$ are the only simple Reeb orbits of $\widetilde\lambda$.

Pullback by $\pi$ is continuous in the $C^\infty$ topology, and the ratio of the lifted periods is $T_1/T_2$. Therefore, choosing the neighborhood $\mathcal{U}$ small enough that $\widetilde \lambda$ belongs to a suitable neighborhood of $\lambda_{a,b} = \pi^*\overline{\lambda}_{a,b}$, Theorem \ref{main:rigidity} gives a strict contactomorphism
$$\Phi:(S^3,\widetilde\lambda) \to (S^3,\lambda_{pT_1,pT_2}),$$
where we have used the identification $\jmath_{pT_1,pT_2}$. Since the ratio is Diophantine, the periods $pT_1$ and $pT_2$ are distinct, so $\Phi$ maps each $\widetilde\gamma_j$ to the corresponding coordinate orbit $K_j$.

To see that $\Phi$ descends, let $h=\Phi \circ g \circ \Phi^{-1}$, where $g(z_1,z_2)=(e^{2\pi i/p} z_1,e^{2\pi i q/p} z_2)$. This is a strict contactomorphism of the target satisfying $h^p=\mathrm{id}_{S^3}$. On the complement of $K_1\cup K_2$, we have
$$ h(I,\theta_1,\theta_2)=(I,\theta_1+u_1(I),\theta_2+u_2(I)).$$ 
Since $p\,(u_1(I),u_2(I))=(0,0)$ in $\T^2$, the continuous function $u = (u_1,u_2)$ takes values in a finite set. Further, the action interval is connected, so $u$ is globally constant. 

For $\mathcal U$ sufficiently small, $\widetilde\gamma_j$ is $C^1$-close to $K_j$, and $z_j/|z_j|$ restricts to an orientation-preserving circle coordinate on $\widetilde\gamma_j$, with its Reeb orientation; see Lemma \ref{lem:hypotheses}. In these coordinates, the rotation numbers of $g$ on $\widetilde\gamma_1,\widetilde\gamma_2$ are $1/p$ and $q/p$, respectively, modulo $\Z$. Since $\Phi$ is a strict contactomorphism, the restrictions of $h$ to $K_1,K_2$ have the same respective rotation numbers. These determine both angles of the coordinate rotation, so $h=g$. Thus $\Phi$ is equivariant and descends to the desired strict contactomorphism $\bar\Phi$.
\end{proof}

\bibliographystyle{alpha}
\bibliography{biblio}

@article{geiges2024bott,
  title={{Bott-integrable Reeb flows on 3-manifolds}},
  author={Geiges, Hansj{\"o}rg and Hedicke, Jakob and Sa{\u{g}}lam, Murat},
  journal={Journal of the London Mathematical Society},
  volume={109},
  number={1},
  pages={e12859},
  year={2024},
  publisher={Wiley Online Library}
}

@article{albers2022pseudorotations,
  author  = {Albers, Peter and Geiges, Hansj{\"o}rg
             and Zehmisch, Kai},
  title   = {Pseudorotations of the {$2$}-disc and
             {Reeb} flows on the {$3$}-sphere},
  journal = {Ergodic Theory Dynam. Systems},
  volume  = {42},
  number  = {2},
  year    = {2022},
  pages   = {402--436},
  doi     = {10.1017/etds.2021.15}
}

@article{cristofaro2016one,
  author  = {Cristofaro-Gardiner, Daniel and Hutchings, Michael},
  title   = {From one {Reeb} orbit to two},
  journal = {J. Differential Geom.},
  volume  = {102},
  number  = {1},
  pages   = {25--36},
  year    = {2016},
  doi     = {10.4310/jdg/1452002876}
}

@article{geiges2022volume,
  author  = {Geiges, Hansj{\"o}rg},
  title   = {What does a vector field know about volume?},
  journal = {J. Fixed Point Theory Appl.},
  volume  = {24},
  year    = {2022},
  pages   = {Paper No. 23, 26},
  doi     = {10.1007/s11784-022-00946-9}
}

@article{abbondandolo2025symplectic,
  author  = {Abbondandolo, Alberto and Benedetti, Gabriele
             and Edtmair, Oliver},
  title   = {Symplectic capacities of domains close to
             the ball and {Banach--Mazur} geodesics
             in the space of contact forms},
  journal = {Duke Math. J.},
  volume  = {174},
  number  = {8},
  year    = {2025},
  pages   = {1567--1646},
  doi     = {10.1215/00127094-2024-0066}
}

@inproceedings{herman1998some,
  title={Some open problems in dynamical systems},
  author={Herman, Michael},
  booktitle={Proceedings of the International Congress of Mathematicians 1998},
  pages={797--808},
  year={1998},
  organization={European Mathematical Society-EMS-Publishing House GmbH}
}

@article{yoccoz1984conjugaison,
  title={Conjugaison diff{\'e}rentiable des
         diff{\'e}omorphismes du cercle dont le nombre
         de rotation v{\'e}rifie une condition diophantienne},
  author={Yoccoz, J.-C.},
  journal={Annales scientifiques de l'{\'E}cole
           Normale Sup{\'e}rieure},
  volume={17},
  number={3},
  pages={333--359},
  year={1984},
  doi={10.24033/asens.1475}
}

@article{herman1979conjugaison,
  title={Sur la conjugaison diff{\'e}rentiable des diff{\'e}omorphismes du cercle {\`a} des rotations},
  author={Herman, Michael R},
  journal={Publications Math{\'e}matiques de l'IH{\'E}S},
  volume={49},
  pages={5--233},
  year={1979}
}

@article{taubes2007seiberg,
  title={The {S}eiberg--{W}itten equations and the {W}einstein conjecture},
  author={Taubes, Clifford Henry},
  journal={Geometry \& Topology},
  volume={11},
  number={4},
  pages={2117--2202},
  year={2007},
  publisher={Mathematical Sciences Publishers}
}

@article{cristofaro2023contact,
  title={{Contact three-manifolds with exactly two simple Reeb orbits}},
  author={Cristofaro-Gardiner, Daniel and Hryniewicz, Umberto and Hutchings, Michael and Liu, Hui},
  journal={Geometry \& Topology},
  volume={27},
  number={9},
  pages={3801--3831},
  year={2023},
  publisher={Mathematical Sciences Publishers}
}

@article{fayad2009herman,
  title={{Herman}'s last geometric theorem},
  author={Fayad, Bassam and Krikorian, Rapha{\"e}l},
  journal={Annales scientifiques de l'{\'E}cole
           Normale Sup{\'e}rieure},
  volume={42},
  number={2},
  pages={193--219},
  year={2009},
  doi={10.24033/asens.2093}
}
\end{document}